\documentclass[12pt]{article}
\usepackage{amsmath,amsfonts,amsthm,amssymb,mathtools,enumerate}
\usepackage{mathrsfs, graphicx,color,latexsym, tikz, calc
}
\usepackage[colorlinks=true,
linkcolor=blue,citecolor=blue,
urlcolor=blue]{hyperref}
\usetikzlibrary{shadows}
\usetikzlibrary{patterns,arrows,decorations.pathreplacing}
\usepackage{rotating}
\usepackage{booktabs}
\usepackage{pifont}
\usepackage{floatrow}
\usepackage{caption}
\usepackage{longtable}

\usepackage{psfrag}
\usepackage{subfigure}
\usepackage{color}

\usepackage{amssymb,latexsym}
\usepackage{amsmath,latexsym}
\usepackage{amscd}
\numberwithin{equation}{section}

\newcommand{\EH}{c_{\mathrm{EHZ}}}
\newcommand{\cs}{c_{\mathrm{EHZ},\tau_0}}

\newcommand{\Fix}{\operatorname{Fix}}
\newcommand{\inter}{\operatorname{int}}
\newcommand{\ip}[2]{\langle #1,#2\rangle}

\newcommand{\om}{\omega_0}
\newcommand{\tr}{\tau_0}

\newcommand{\R}{{\mathbb R}}

\newtheorem{theorem}{Theorem}[section]

\newtheorem{corollary}[theorem]{Corollary}

\newtheorem{definition}[theorem]{Definition}

\newtheorem{guess}[theorem]{Conjecture}

\title{\bf \Large A counterexample to subadditivity for the symmetric Ekeland-Hofer-Zehnder capacity}
\date{June, 2025}
\author{{Kun Shi$^{a,}$\footnote{Corresponding author. Shi is supported by Shandong Provincial Natural Science Foundation (Grant No. ZR2025QC1510).}\setcounter{footnote}{-1}\footnote{\emph{E-mail address:} kunshi@sdut.edu.cn (K. Shi).}}\\[2mm]
	\small $^a$School of Mathematics and Statistics,
	Shandong University of Technology, \\
	\small  Zibo, Shandong, 255049, China\\
}

\date{ }
\begin{document}

    \begingroup
    \renewcommand{\textasteriskcentered}{\ensuremath{\ast}}
    \maketitle
    \endgroup
	\begin{abstract}
In this paper, we give a counterexample to show symmetrical Ekeland-Hofer-Zehnder symplectic capacities can not satisfy subadditivity. Specifically, We construct a convex polytope in dimension six for which a single hyperplane cut preserves the real structure on both pieces and the sum of their symmetric Ekeland-Hofer-Zehnder capacities is strictly smaller than the capacity of the polytope. As a corollary, we show that symmetrical Ekeland-Hofer-Zehnder symplectic capacities do not coincide in Ekeland-Hofer-Zehnder symplectic capacities, even within the class of convex bodies.
\end{abstract}

{\small \noindent{{\bf Keywords:} Symmetrical Ekeland-Hofer-Zehnder symplectic capacities, symmetrical symplectic capacity, subadditivity}\par}
	
\noindent{{\bf 2020 Mathematics Subject Classification.}  53D35, 53C23, 57R17.}

\tableofcontents

\section{Introduction}
\setcounter{equation}{0}

Recall that a \textsf{real symplectic manifold} is a triple $(M, \omega, \tau)$ consisting of a symplectic manifold $(M, \omega)$ and an anti-symplectic involution $\tau$ on $(M,\omega)$, i.e., $\tau^*\omega=-\omega$ and $\tau^2=id_{M}$. A canonical example is the standard linear symplectic space $(\mathbb{R}^{2n}, \omega_0)$ with $\omega_0=\sum_{i=1}^{n}dx_i\wedge dy_i$
and the canonical involution
$$
\tau_0(x, y)=(x, -y).
$$

Let $\tau$ be a linear anti-symplectic involution on $(\mathbb{R}^{2n}, \omega_0)$,
and let the convex bounded domain $D\subset \mathbb{R}^{2n}$ be  $\tau$-invariant, i.e., $\tau D= D$.
A nonconstant absolutely continuous loop $u$ from $[0,T]$ (for some $T>0$) to the boundary $\mathcal{S}$ of $D$
is called a \textsf{generalized $\tau$-brake closed characteristic} on $\mathcal{S}$ if it satisfies
$$
\dot{u}(t)\in J_{2n}N_{\mathcal{S}}(u(t))\;\hbox{a.e. on\;$[0,T]$}\quad \hbox{and}\quad u(T-t)=\tau(u(t))\;\forall t\in[0, T],
$$
 where $J_{2n}=\left(
           \begin{array}{cc}
             0 & -I_n \\
             I_n & 0 \\
           \end{array}
         \right)$
and $N_{\mathcal{S}}(x)=\{u\in\mathbb{R}^{2n}\,|\,\langle y-x, u\rangle\leqslant 0, \forall y\in D\}$.

To study this kind of characteristics, Liu and Wang \cite{LW12} first introduced  the concept of symmetrical Hofer-Zehnder symplectic capacity for symmetrical symplectic manifolds.

Jin and Lu \cite{JinLu1915} defined the symmetrical Ekeland-Hofer symplectic capacity and proved that for a $\tau$-invariant convex domain $D\subset\mathbb{R}^{2n}$, both the symmetrical Hofer-Zehnder symplectic capacity and the symmetrical Ekeland-Hofer symplectic capacity are given by
$$
c_{{\rm EHZ}, \tau}(D, \omega_0):=\min\{A(u)>0\,|\, u \text{ is a }\tau\text{-brake closed characteristic on } \partial D\},
 $$
 where $A(u)$ is the action of $u$  defined by
  \begin{equation}\label{e:action1}
A(u)=\frac{1}{2}\int_0^T\langle -J_{2n}\dot{u}, u\rangle dt.
\end{equation}
 The quantity $ c_{{\rm EHZ},\tau}(D, \omega_0)$ is referred to as the \textsf{symmetrical Ekeland-Hofer-Zehnder symplectic capacity} of the $\tau$-invariant convex domain $(D, \omega_0, \tau)$. In addition to this representation formula, Rongrong Jin and Guangcun Lu also obtain several other results, such as an analogue of a theorem by Evgeni Neduv, a Brunn-Minkowski type inequality and
results on Minkowski billiard trajectories.

Following the definition of Ekeland and Hofer's symplectic capacity (\cite{EH89, EH90, HZ90}), we introduce
the following concept.
\begin{definition}\label{def:sym}
A \textsf{symmetrical symplectic capacity} is a function $c$ which assigns to a symplectic manifold $(M, \omega, \tau)$ a number $c(M, \omega, \tau)\in[0, +\infty]$ satisfying the following properties:
\begin{description}
\item[(Monotonicity)] For two real symplectic manifolds $(M_1, \omega_1, \tau_1)$ and $(M_2, \omega_2, \tau_2)$, if there exists a real symplectic embedding $\psi:(M_1, \omega_1,\tau_1)\rightarrow (M_2, \omega_2, \tau_2)$(i.e., a symplectic embedding $\psi$ satisfying $\psi\circ\tau_1=\tau_2\circ\psi$), then $c(M_1, \omega_1, \tau_1)\leqslant c(M_2, \omega_2, \tau_2)$;
\item[(Conformality)] $c(M, \alpha\omega, \tau)=|\alpha|c(M, \omega, \tau)$ for $\alpha\neq 0$;
\item[(Nontriviality)] $0<c\big(B^{2n}(1), \omega_0, \tau_0\big)$ and $c\big(Z^{2n}(1), \omega_0, \tau_0\big)<\infty$,
where \begin{eqnarray*}
  B^{2n}(r)&=&\left\{(x_1, \cdots, x_n, y_1,\cdots,y_n)\in\mathbb{R}^{2n}\,\Big|\, \sum^n_{i=1}(x_i^2+y_i^2)<r^2\right\}, \quad\\
   Z^{2n}(R)&=&\left\{(x_1, \cdots, x_n, y_1,\cdots,y_n)\in\mathbb{R}^{2n}\,\Big|\, x_1^2+y_1^2<R^2\right\}.
  \end{eqnarray*}
\end{description}
Moreover, such a symmetrical symplectic capacity is called \textsf{normalized} if it also satisfies
\begin{description}
\item[(Normalization)] $c\big(B^{2n}(1), \omega_0, \tau_0\big)=c\big(Z^{2n}(1), \omega_0, \tau_0\big)=\pi$.
\end{description}

\end{definition}

By Proposition~1.2 and Corollaries~1.13 and 1.16 in \cite{JinLu1915}, the symmetric Hofer-Zehnder capacity provides an example of such a capacity. Such symmetric capacities exhibit distinctly different behaviors in many respects.

This paper concerns subadditivity of symmetric Ekeland-Hofer-Zehnder symplectic capacity. The Ekeland-Hofer-Zehnder capacity is
subadditive under a hyperplane cut by \cite[Theorem 1.8]{PH19}.About symmetric Ekeland-Hofer-Zehnder symplectic capacity, we have the following result.

We write $\cs(P)=c_{\mathrm{EHZ},\tau_0}(P,\omega_0)$ and use
coordinates $(q,p)\in\R^3\times\R^3$. In particular,
\[
 \tr(q,p)=(q,-p),\qquad \Fix(\tr)=\R^3\times\{0\},\qquad
 \om((a,b),(c,d))=\ip{a}{d}-\ip{c}{b}.
\]

\begin{theorem}\label{th:cut}
There exists a $\tr$-invariant convex polytope $K\subset\R^6$ such
that the hyperplane $H=\{(q,p):q_1=0\}$ cuts $K$ into two
$\tr$-invariant convex polytopes
\[
 K_1=K\cap\{q_1\geqslant0\},\qquad
 K_2=K\cap\{q_1\leqslant0\}
\]
satisfying
\begin{equation}\label{e:cut}
 \cs(K_1)+\cs(K_2)\leqslant4
 <\frac{192}{47}\leqslant\cs(K_1\cup K_2).
\end{equation}
In particular, the symmetrical Ekeland-Hofer-Zehnder capacity
fails to be subadditive even under a single hyperplane cut
preserving each of the two pieces.
\end{theorem}

Another interesting problem concerns the relationship between
the cEkeland-Hofer-Zehnder symplectic capacities and symmetric Ekeland-Hofer-Zehnder capacities.

Let $D\subset\mathbb{R}^{2n}$ be a compact convex domain
with smooth boundary containing the origin in its interior.
Assume that $D$ is invariant under an anti-symplectic
involution $\tau$ and that
$\partial D\cap{\rm Fix}(\tau)\neq\emptyset$.
Kim, Kim and Kwon \cite{K22} introduced the symmetric ratio
of the symmetric convex hypersurface $(\partial D,\tau)$,
defined by
\[
 \mathcal{R}(\partial D,\tau)
 :=
 \frac{\ell_{\min}^{\rm sym}(\partial D,\tau)}
      {\ell_{\min}(\partial D)},
\]
where $\ell_{\min}(\partial D)$ and
$\ell_{\min}^{\rm sym}(\partial D,\tau)$ denote the minimal
actions of closed characteristics and symmetric closed
characteristics on $\partial D$, respectively.

Using methods from Floer theory, Kim, Kim and Kwon
\cite[Theorem~1.3]{K22} proved that
\begin{equation}\label{e:KKK}
 1\leqslant\mathcal{R}(\partial D,\tau)\leqslant2.
\end{equation}
They also raised the question of whether the symmetric
ratio of every symmetric convex hypersurface in
$\mathbb{R}^{2n}$ is equal to one.

When $\tau$ is linear, the representation formulas for
the classical and symmetric Ekeland-Hofer-Zehnder capacities
yield
\[
 \mathcal{R}(\partial D,\tau)
 =
 \frac{c_{{\rm EHZ},\tau}(D,\omega_0)}
      {c_{\rm EHZ}(D)}.
\]
Consequently, the estimate \eqref{e:KKK} can be written as
\[
 c_{\rm EHZ}(D)
 \leqslant c_{{\rm EHZ},\tau}(D,\omega_0)
 \leqslant 2c_{\rm EHZ}(D).
\]

Motivated by the above question, it is natural to consider
the following conjecture for $\tau$-invariant bounded
convex domains, without any smoothness assumption on
their boundaries.

\begin{guess}\label{con}
Let $\tau$ be a given linear anti-symplectic involution on $(\mathbb{R}^{2n}, \omega_0)$ and let
$D\subset\mathbb{R}^{2n}$ be a $\tau$-invariant bounded convex domain such that $\partial D\cap{\rm Fix}(\tau)\neq\emptyset$. Then
$$c_{\rm EHZ}(D)= c_{{\rm EHZ}, \tau}(D, \omega_0).$$
\end{guess}

In fact, applying Theorem~\ref{th:cut}, we can obtain that the following Conjecture~\ref{con} fails. 
\begin{corollary}\label{cor:strict}
There exists a $\tau_0$-invariant convex polytope
$K\subset\R^6$ such that
\[
 c_{\mathrm{EHZ}}(K)
 <
 c_{\mathrm{EHZ},\tau_0}(K,\omega_0).
\]
More precisely, the polytope $K$ constructed in
Theorem~\ref{th:cut} satisfies
\[
 c_{\mathrm{EHZ}}(K)
 \leqslant4
 <\frac{192}{47}
 \leqslant c_{\mathrm{EHZ},\tau_0}(K,\omega_0).
\]
\end{corollary}

\begin{proof}
By the subadditivity of the Ekeland-Hofer-Zehnder
capacity under hyperplane cuts
\cite[Theorem~1.8]{PH19}, together with
Theorems~\ref{th:JL1} and~\ref{th:cut}, we obtain
\begin{align*}
 \EH(K)
 &\leqslant \EH(K_1)+\EH(K_2)\\
 &\leqslant \cs(K_1)+\cs(K_2)\\
 &\leqslant4\\
 &<\frac{192}{47}\\
 &\leqslant\cs(K).
\end{align*}
This completes the proof.
\end{proof}
This paper is organized as follows. In Section~\ref{sec:2}, we first establish an explicit combinatorial formula for the symmetric Ekeland-Hofer-Zehnder capacity of a $\tau_0$-invariant convex polytope $K\subset\mathbb{R}^{2n}$ (Theorem~\ref{th:comb}). In Section~\ref{sec:3}, we construct a convex polytope in dimension six for which a single hyperplane cut preserves the real structure on both pieces and the sum of their symmetric Ekeland-Hofer-Zehnder capacities is strictly smaller than the capacity of the polytope.

\section*{Acknowledgments}
\noindent
Kun Shi is supported by Natural Science Foundation of Shandong Province (Grant No. ZR2025QC1510).
\section*{Artificial intelligence disclosure} The author provided the construction approach and proof method for the example. ChatGPT 6.3 Astra assisted the author in resolving technical difficulties and developing proofs. All proofs were independently verified by the author,
who takes full responsibility for the content and mathematical correctness of the work.
\section{Preliminary}\label{sec:2}

The study of relationships between different capacities is an important topic in symplectic geometry, contributing to a deeper understanding of their properties. A key result regarding the symmetrical Ekeland-Hofer-Zehnder symplectic capacity is as follows.

\begin{theorem}[\hbox{\cite[Corollary~1.16]{JL1917}}]\label{th:JL1}
For a $\tau_0$-invariant convex bounded domain $D\subset\mathbb{R}^{2n}$ it holds that
$$c_{\rm EHZ}(D)\leqslant c_{{\rm EHZ},\tau_0}(D, \omega_0)=2c_{\rm LR}(D, D\cap\mathbb{R}^{n,0})\leqslant 2 c_{\rm EHZ}(D), $$
where
$$
\mathbb{R}^{n,k}=\{x\in\mathbb{R}^{2n}|x=(q_1, \cdots, q_n, p_1, \cdots, p_k, 0, \cdots, 0)\},\quad k=0,\cdots,n.
$$
\end{theorem}

Recall that $c_{\rm EHZ}(D)$ denotes the classical Ekeland-Hofer-Zehnder symplectic capacity of $D\subset\mathbb{R}^{2n}$ (see \cite{EH89, EH90, HZ90}) and $c_{\rm LR}(D, D\cap\mathbb{R}^{n,0})$ represents coisotropic Ekeland-Hofer-Zehnder capacity of $D\subset\mathbb{R}^{2n}$ relative to $\mathbb{R}^{n,0}$  (see \cite{JL1917, JL1918, LR13}).

By Theorem~\ref{th:JL1},  the symmetrical Ekeland-Hofer-Zehnder symplectic capacity of a $\tau_0$-invariant bounded convex domain $D\subset\mathbb{R}^{2n}$ equals twice the coisotropic Ekeland-Hofer-Zehnder capacity $c_{\rm LR}(D, D\cap\mathbb{R}^{n,0})$. Consequently, for a $\tau_0$-invariant convex polytope in $\mathbb{R}^{2n}$, \cite[Theorem 1.2]{SL2021}
yields the following explicit formula for its symmetric Ekeland-Hofer-Zehnder capacity.
\begin{theorem}\label{th:comb}
If $K$ is a $\tau_0$-invariant convex polytope with   $(2n-1)$-dimensional facets $\{F_i\}_{i=1}^{{\bf F}_K}$,
   $n_i$ is the unit outer normal to $F_i$, and  $h_i = h_K(n_i)$ the ``\textbf{oriented height}'' of $F_i$ given by
  the support function of $K$, $h_K(y) := \sup_{x \in K} \langle x, y \rangle$. Suppose $K\cap{\rm Fix}(\tau_0)\neq\emptyset$.
 Then
\[
 c_{{\rm EHZ},\tau_0}(K,\omega_0)=
 \left[
 \max_{\substack{(\beta_i)\in M(K)\\ \sigma\in S_{{\bf F}_K}}}
 \sum_{1\leqslant j<i\leqslant{\bf F}_K}
 \beta_{\sigma(i)}\beta_{\sigma(j)}
 \omega_0(n_{\sigma(i)},n_{\sigma(j)})
 \right]^{-1},
\]
where
\begin{equation}\label{e:2}
M(K)=\left\{(\beta_i)_{i=1}^{{\bf F}_K}\,\bigg|\,\beta_i\geqslant
0,\;\sum_{i=1}^{{\bf F}_K}\beta_ih_i=1,\;\sum_{i=1}^{{\bf F}_K}\beta_iJ_{2n} n_i\in{\rm Fix}(\tau_0)\right\}.
\end{equation}
\end{theorem}

\section{Failure of subadditivity under an invariant cut}\label{sec:3}
\setcounter{equation}{0}

\begin{proof}
\noindent\textit{Step 1. Construction of the polytope and the cut.}
Let
\[
 \begin{aligned}
 a_1&=\tfrac{1}{\sqrt3}(1,1,1),&
 a_2&=\tfrac{1}{\sqrt3}(1,-1,-1),\\
 a_3&=\tfrac{1}{\sqrt3}(-1,1,-1),&
 a_4&=\tfrac{1}{\sqrt3}(-1,-1,1).
 \end{aligned}
\]
These four vectors span $\R^3$ and satisfy
\begin{equation}\label{e:tetra}
 \sum_{i=1}^4a_i=0,\qquad
 \ip{a_i}{a_j}=
 \begin{cases}
  1,&i=j,\\
  -1/3,&i\ne j.
 \end{cases}
\end{equation}
Define
\begin{equation}\label{e:K}
 K=\big\{(q,p)\in\R^3\times\R^3:
 \ip{a_i}{q}+|\ip{a_i}{p}|\leqslant1,\quad i=1,\ldots,4\big\}.
\end{equation}
The eight linear inequalities in \eqref{e:K} are strict at the
origin. For every $(q,p)\in K$, $i=1,\cdots,4$, we have $\ip{a_i}{q}\leqslant1$ and
\[
 \ip{a_i}{q}=-\sum_{j\ne i}\ip{a_j}{q}\geqslant-3,\qquad
 \sum_{i=1}^4|\ip{a_i}{p}|\leqslant4,
\]
where the last inequality follows by summing \eqref{e:K}.

Since $\|a_i\|=1$, the
Cauchy--Schwarz inequality yields
\[
 \ip{a_i}{q}+|\ip{a_i}{p}|
 \leqslant\|q\|+\|p\|
 \leqslant\sqrt{2}\|(q,p)\|
\]
for every $i=1,\ldots,4$.
Therefore,
\[
 B^6\left(\frac1{\sqrt2}\right)
 \subseteq K.
\]
In particular, $0\in\inter K$.
Since $K$ is the intersection of eight closed
half-spaces, we conclude that $K$ is a
full-dimensional convex polytope. The absolute
values in \eqref{e:K} imply $\tr K=K$.

Put $e_1=(1,0,0)$ and
\[
 v=a_1+a_2=-(a_3+a_4)=\frac{2}{\sqrt3}e_1.
\]
Let $H=\{(q,p)\in\mathbb{R}^6:\ip{v}{q}=0\}=\{q_1=0\}$, and the two pieces in the theorem
are obtained by imposing $\ip{v}{q}\geqslant0$ and
$\ip{v}{q}\leqslant0$, respectively. These conditions involve only
$q$, so $\tr K_1=K_1$ and $\tr K_2=K_2$. Moreover,
$K_1\cup K_2=K$ and $K_1\cap K_2=K\cap H$.

\medskip
\noindent\textit{Step 2. Facets, unit outer normals and oriented heights.}
For $1\leqslant i\leqslant4$ and $\varepsilon\in\{1,-1\}$, set
\[
 F_i^\varepsilon=
 \big\{(q,p)\in K:\ip{a_i}{q}
                  +\varepsilon\ip{a_i}{p}=1\big\}=\big\{(q,p)\in K:\ip{(a_i, \varepsilon a_i)}{(q,p)}=1\big\}.
\]
We claim that each of these sets is a facet of $K$ and that each
facet is cut into two five-dimensional pieces by $H$.
Indeed, for $i=1, \cdots, 4$, the point $z_i^\varepsilon=(0,\varepsilon a_i)$ belongs to
$H$ and satisfies
\[
 \ip{(a_i,\varepsilon a_i)}{z_i^\varepsilon}=1,\qquad
 \ip{(a_i,-\varepsilon a_i)}{z_i^\varepsilon}=-1.
\]
For $j\ne i$ and $\delta\in\{1,-1\}$,
\[
 \ip{(a_j,\delta a_j)}{z_i^\varepsilon}
 =\delta\varepsilon\ip{a_j}{a_i}
 =-\frac{\delta\varepsilon}{3}\leqslant\frac13<1.
\]
Thus, among the eight linear inequalities defining $K$,
only the inequality
\[
 \ip{(a_i,\varepsilon a_i)}{(q,p)}\leqslant1
\]
holds with equality at $z_i^\varepsilon$, while all
the other seven inequalities are strict. That is, $z_i^\varepsilon\in F_i^\varepsilon $ and  $z_i^\varepsilon$ do not belong to the other seven sets.

Let
\[
 L_i^\varepsilon=
 \left\{x\in\R^6:
 \ip{(a_i,\varepsilon a_i)}{x}=1\right\}.
\]
By continuity, there exists a sufficiently small
$r>0$ such that all the other seven inequalities
remain strict throughout $B(z_i^\varepsilon,r)$.
Consequently,
\[
 B(z_i^\varepsilon,r)\cap L_i^\varepsilon
 \subseteq K\cap L_i^\varepsilon
 =F_i^\varepsilon.
\]
Since $L_i^\varepsilon$ is a five-dimensional
affine hyperplane, it follows that
\[
 \dim F_i^\varepsilon=5
\]
and $z_i$ is in the relative interior of $F_i^\varepsilon$.
Moreover, since $z_i^\varepsilon\in H$, we obtain
the hyperplane $H$ passes through the interior of $F_i^\varepsilon$.
Hence both $K_1$ and $K_2$ retain all
eight original facets. Since $0\in\inter K\cap H$, the commonsection $K\cap H$ is a further five-dimensional facet of each piece.
Consequently,
\[
 {\bf F}_K=8,\qquad {\bf F}_{K_1}={\bf F}_{K_2}=9.
\]

Number the facets of $K$ by $F_i=F_i^+$ and $F_{i+4}=F_i^-$
for $1\leqslant i\leqslant4$. Use the same indices for their
restrictions to $K_1$ and $K_2$. Since $\|(a_i,\pm a_i)\|=\sqrt2$,
the unit outer normals and their oriented heights are
\begin{equation}\label{e:normals}
 n_i=\frac{(a_i,a_i)}{\sqrt2},\qquad
 n_{i+4}=\frac{(a_i,-a_i)}{\sqrt2},\qquad
 h_i=h_{i+4}=\frac1{\sqrt2},\quad 1\leqslant i\leqslant4.
\end{equation}
The ninth facet $K\cap H$ has opposite outer normals in the two
pieces $K_1$ and $K_2$. More precisely,
\begin{equation}\label{e:ninth}
 n_9^{(1)}=(-e_1,0),\qquad n_9^{(2)}=(e_1,0),\qquad
 h_9^{(1)}=h_9^{(2)}=0.
\end{equation}

\medskip
\noindent\textit{Step 3. Upper bounds for the two pieces.}
For $P=K,K_1$ or $K_2$, write $n_i=(b_i,c_i)$ and, following
Theorem~\ref{th:comb}, put
\begin{equation}\label{e:objective}
 S_P(\beta,\sigma)=
 \sum_{1\leqslant j<i\leqslant{\bf F}_P}
 \beta_{\sigma(i)}\beta_{\sigma(j)}
 \om(n_{\sigma(i)},n_{\sigma(j)}).
\end{equation}
Since $J_6n_i=(-c_i,b_i)$, the last condition in \eqref{e:2}
is equivalent to $\sum_i\beta_i b_i=0$. Thus
\begin{equation}\label{e:maximum}
 \frac{1}{\cs(P)}
 =\max_{\beta\in M(P),\ \sigma\in S_{{\bf F}_P}} S_P(\beta,\sigma).
\end{equation}
A single admissible pair gives a lower bound for this maximum and
hence an upper bound for $\cs(P)$.

For $K_1$, take
\[
 \beta_1=\beta_6=\frac1{\sqrt2},\qquad
 \beta_9=\frac1{\sqrt3},\qquad
 \beta_i=0\quad(i\notin\{1,6,9\}).
\]
Using \eqref{e:normals} and \eqref{e:ninth}, we obtain
\[
 \sum_{i=1}^9\beta_i h_i
 =\frac12+\frac12+0=1,\qquad
 \sum_{i=1}^9\beta_i b_i
 =\frac12(a_1+a_2)-\frac1{\sqrt3}e_1=0.
\]
Hence $\beta\in M(K_1)$. Choose a permutation whose first three
entries are $(6,9,1)$, with the remaining indices in any order.
In \eqref{e:objective} the later normal is the first argument of
$\om$. The three nonzero pairings are therefore
\begin{align*}
 \om(n_9^{(1)},n_6)
 &=\frac1{\sqrt2}\ip{e_1}{a_2}=\frac1{\sqrt6},\\
 \om(n_1,n_9^{(1)})
 &=\frac1{\sqrt2}\ip{a_1}{e_1}=\frac1{\sqrt6},\\
 \om(n_1,n_6)&=-\ip{a_1}{a_2}=\frac13.
\end{align*}
It follows that
\[
 S_{K_1}(\beta,\sigma)
 =\frac{\beta_9\beta_6}{\sqrt6}
  +\frac{\beta_1\beta_9}{\sqrt6}
  +\frac{\beta_1\beta_6}{3}
 =\frac16+\frac16+\frac16=\frac12.
\]
Thus $\cs(K_1)\leqslant2$.

For $K_2$ take the first three entries of the permutation to be
$(8,9,3)$ and choose
\[
 \beta_3=\beta_8=\frac1{\sqrt2},\qquad
 \beta_9=\frac1{\sqrt3},\qquad
 \beta_i=0\quad(i\notin\{3,8,9\}).
\]
The weighted heights again sum to one. The configuration components
sum to $(a_3+a_4)/2+e_1/\sqrt3=0$. Since
$\ip{a_3}{e_1}=\ip{a_4}{e_1}=-1/\sqrt3$ and $\ip{a_3}{a_4}=-1/3$,
\[
 \om(n_9^{(2)},n_8)=\om(n_3,n_9^{(2)})=\frac1{\sqrt6},
 \qquad \om(n_3,n_8)=\frac13.
\]
Hence $S_{K_2}(\beta,\sigma)=1/2$ and $\cs(K_2)\leqslant2$.
Combining the two estimates yields
\begin{equation}\label{e:sum}
 \cs(K_1)+\cs(K_2)\leqslant4.
\end{equation}

\medskip
\noindent\textit{Step 4. A lower bound for the uncut polytope.}
We now estimate $S_K(\beta,\sigma)$ for \emph{every}
$\beta\in M(K)$ and $\sigma\in S_8$. By \eqref{e:normals}, the two
constraints in \eqref{e:2} give
\[
 \sum_{i=1}^4\frac{\beta_i+\beta_{i+4}}{\sqrt2}=1,\qquad
 \sum_{i=1}^4\frac{\beta_i+\beta_{i+4}}{\sqrt2}a_i=0.
\]
Set $\lambda_i=(\beta_i+\beta_{i+4})/\sqrt2$. For each $j$,
taking the inner product of the second identity with $a_j$ and
using \eqref{e:tetra} gives
\[
 0=\lambda_j-\frac13\sum_{i\ne j}\lambda_i
   =\lambda_j-\frac13(1-\lambda_j)
   =\frac{4\lambda_j-1}{3}.
\]
Thus $\lambda_j=1/4$ for every $j$. All possible splittings of the
weights between the two reflected facets are described by
\begin{equation}\label{e:split}
 \beta_i=\frac{t_i}{2\sqrt2},\qquad
 \beta_{i+4}=\frac{1-t_i}{2\sqrt2},\qquad
 0\leqslant t_i\leqslant1,\quad i=1,\ldots,4.
\end{equation}

For $1\leqslant i,j\leqslant4$, direct computation gives
\begin{equation}\label{e:pair}
 \begin{aligned}
 \om(n_i,n_j)&=\om(n_{i+4},n_{j+4})=0,\\
 \om(n_i,n_{j+4})&=-\ip{a_i}{a_j}
 =\begin{cases}
 -1,&i=j,\\
 1/3,&i\ne j.
 \end{cases}
 \end{aligned}
\end{equation}
Each pair $\{n_i,n_{j+4}\}$ occurs exactly once in
\eqref{e:objective}, with its sign determined by the order.
Taking absolute values and applying \eqref{e:split} yields
\begin{equation}\label{e:abs}
 16 S_K(\beta,\sigma)
 \leqslant 2\sum_{i=1}^4 t_i(1-t_i)
 +\frac23\sum_{\substack{1\leqslant i,j\leqslant4\\ i\ne j}}
                 t_i(1-t_j).
\end{equation}
To simplify the right hand side, set $\delta_i=t_i-1/2$ and
$d=\sum_{i=1}^4\delta_i$. Then
\[
 \sum_{i=1}^4t_i(1-t_i)=1-\sum_{i=1}^4\delta_i^2,\qquad
 \sum_{i,j=1}^4t_i(1-t_j)=(2+d)(2-d)=4-d^2.
\]
Subtracting the first sum from the second, we obtain
\begin{align*}
 \sum_{\substack{1\leqslant i,j\leqslant4\\ i\ne j}}t_i(1-t_j)&=\sum_{i,j=1}^4t_i(1-t_j)-\sum_{i=1}^4t_i(1-t_i)\\
 &=4-d^2-1+\sum_{i=1}^4\delta_i^2=3-d^2+\sum_{i=1}^4\delta_i^2
\end{align*}

Consequently,
\begin{align}\label{e:quadratic}
 16S_K(\beta,\sigma)&\leqslant 2(1-\sum_{i=1}^4\delta_i^2)+\frac23(3-d^2+\sum_{i=1}^4\delta_i^2)\\
 &=4-\frac43\sum_{i=1}^4\delta_i^2-\frac23d^2.
\end{align}
The bound $16S_K\leqslant4$ alone would give only $\cs(K)\geqslant4$.
To obtain a strict gap we distinguish two cases.

\smallskip
\noindent\textit{Case 1.} Suppose $|\delta_i|\geqslant1/4$ for some $i$.
By \eqref{e:quadratic},
\[
 16S_K(\beta,\sigma)\leqslant
 4-\frac43\left(\frac14\right)^2=\frac{47}{12}.
\]

\smallskip
\noindent\textit{Case 2.} Suppose $|\delta_i|<1/4$ for every $i$.
Then $t_i>1/4$ and $1-t_i>1/4$ for all $i$.
Write $n_i\prec n_j$ if $\sigma^{-1}(i)<\sigma^{-1}(j)$.
By \eqref{e:objective} and \eqref{e:pair}, positivity of all the
mixed terms would require
\[
 n_i\prec n_{i+4}\quad(1\leqslant i\leqslant4),\qquad
 n_{j+4}\prec n_i\quad(i\ne j,\ 1\leqslant i,j\leqslant4).
\]
Indeed, the diagonal pairing is positive only when it is taken as
$\om(n_{i+4},n_i)$, whereas the off-diagonal pairing is positive
only when it is taken as $\om(n_i,n_{j+4})$. In particular, the
indices $1$ and $2$ would force
\[
 n_1\prec n_5\prec n_2\prec n_6\prec n_1,
\]
which is impossible. At least one term in $16S_K(\beta,\sigma)$
is therefore negative. Its absolute value is at least
\[
 16\beta_i\beta_{j+4}|\om(n_i,n_{j+4})|
 \geqslant\frac23\,t_i(1-t_j)
 \geqslant\frac23\left(\frac14\right)^2=\frac1{24}.
\]
Replacing a negative term by its absolute value increases the sum
by twice its magnitude. Thus the right hand side of \eqref{e:abs}
exceeds the actual sum by at least $2/24$. Since that right hand
side is at most four, we again obtain
\[
 16S_K(\beta,\sigma)\leqslant4-\frac2{24}=\frac{47}{12}.
\]
In either case, \eqref{e:maximum} gives
\[
 \frac1{\cs(K)}=\max_{\beta\in M(K),\ \sigma\in S_8}
 S_K(\beta,\sigma)\leqslant\frac{47}{192}.
\]
Together with \eqref{e:sum} and $K_1\cup K_2=K$, this proves
\eqref{e:cut}.
\end{proof}

%
%

\section*{Conflict of interest}
 The authors state that there is no conflict of interest.


\begin{thebibliography}{99}
\bibitem{EH89} I. Ekeland and H. Hofer,  Symplectic topology and Hamiltonian dynamics, {\it Math. Z.}, {\bf 200}(1989), 355-378.
\bibitem{EH90} I. Ekeland and H. Hofer, Symplectic topology and Haniltonian dynamics II, {\it Math. Z.}, {\bf 203}(1990), 553-567.
\bibitem{PH19} P. Haim-Kislev, On the symplectic size of convex polytopes, {\it  Geom. Funct. Anal.}, {\bf 29}(2019), 440-463.
\bibitem{HZ90} H. Hofer and E. Zehnder, A new capacity for symplectic  manifolds, {\it Analysis et cetera} 1990, 405-429.
\bibitem{JinLu1915} R. Jin, G. Lu, Representation formula for symmetrical symplectic capacity and applications, {\it Discrete Contin. Dyn. Syst.}, {\bf 40(8)}(2020), 4705-4765.
\bibitem{JL1917} R. Jin, G. Lu, Coisotropic Hofer-Zehnder capacities of convex domains
and related results, {\it J. Fixed Point Theory Appl.}, {\bf 25}(2023), No. 54.
\bibitem{JL1918} R. Jin, G. Lu, Coisotropic Ekeland-Hofer capacities, {\it Proc. R. Soc. Edinb. Sect. A-Math.}, {\bf 153}(2023), 1564-1608.
\bibitem{K22} J. Kim, S. Kim, M. Kwon, Remarks on the systoles of symmetric convex
hypersurfaces and symplectic capacities, {\it J. Fixed Point Theory Appl.}, {\bf 24(2)}(2022), No. 28.
\bibitem{LR13} S. Lisi, A. Rieser, Coisotropic Hofer-Zehnder capacities and non-squeezing for relative embeddings,
{\it J. Symplectic Geom.}, {\bf 18(3)}(2020), 819-865.
\bibitem{LW12} C. Liu and Q. Wang, Symmetrical symplectic capacity with applications, {\it Discrete
Contin. Dyn. Syst.}, {\bf 32}(2012), 2253-2270.
\bibitem{SL2021} K. Shi and G. Lu, Combinatorial formulas for some generalized Ekeland-Hofer-Zehnder capacities of convex polytopes, {\it J. Fixed Point Theory Appl.},  {\bf 23(4)}(2021), No. 67.
\end{thebibliography}
\end{document}